\documentclass[runningheads,envcountsame,orivec]{llncs}
\usepackage[T1]{fontenc}
\usepackage{lmodern}
\usepackage{amsmath,amssymb,booktabs}
\usepackage[only,llbracket,rrbracket]{stmaryrd}
\SetSymbolFont{stmry}{bold}{U}{stmry}{m}{n}
\usepackage{tikz}
\usetikzlibrary{arrows.meta}
\usepackage{microtype}
\usepackage[hidelinks,hypertexnames=false,bookmarksdepth=2,bookmarksnumbered]{hyperref}
\hypersetup{pdftitle={Finite Model Property for IKt4 and IKtS4},
 pdfauthor={Fei Liang and Zhe Lin},pdfsubject={The finite model property for intuitionistic tense logics},
 pdfkeywords={intuitionistic tense logic, finite model property, sequent calculus, decidability}}
\newcommand{\vfour}{\ensuremath{\mathsf{IKt4}}}
\newcommand{\vsfour}{\ensuremath{\mathsf{IKtS4}}}
\newcommand{\calct}{\ensuremath{\mathsf{GIKt}}}
\newcommand{\calcf}{\ensuremath{\mathsf{GIKt4}}}
\newcommand{\calcs}{\ensuremath{\mathsf{GIKtS4}}}
\newcommand{\G}{\mathrm{G}}
\newcommand{\br}{\star'}
\newcommand{\sfm}{\mathrm{sf}}
\newcommand{\md}{\operatorname{md}}
\newcommand{\Sub}{\operatorname{Sub}}
\newcommand{\cls}[1]{\llbracket#1\rrbracket}
\newcommand{\alt}{\mathbin{\mid}}
\newcommand{\sat}{\mathrel{\Rightarrow_d}}
\newcommand{\rulepair}[3]{\mbox{\small\(\displaystyle\frac{#1}{#2}\,{\scriptstyle(#3)}\)}}
\newcommand{\der}{\vdash_{\G}}

\newcommand{\nder}{\nvdash_{\G}}
\newcommand{\classd}[1]{\cls{#1}_{d}}
\newcommand{\alg}{\mathcal{A}}
\newcommand{\quot}{\mathcal{Q}}
\newcommand{\vari}{\mathbf{Var}}
\newcommand{\ikt}{\mathsf{IKt}}
\newcommand{\ist}{\mathsf{ISt}}
\begin{document}
\title{The Finite Model Property for \texorpdfstring{\\}{ } \vfour{} and \vsfour}
\titlerunning{The Finite Model Property for IKt4 and IKtS4}
\author{Fei Liang\inst{1,2} \and Zhe Lin\inst{3}}
\authorrunning{F. Liang and Z. Lin}
\institute{School of Philosophy and Social Development, Shandong University, Jinan, China
\and Institute of Concept and Reasoning, Shandong University, Jinan, China
\and Department of Philosophy, Xiamen University, Xiamen, China}
\maketitle

\begin{abstract}
We prove the finite model (algebraic model) property for the intuitionistic tense logics
\vfour{} and \vsfour{}. The finite quotient of Liang and Lin~\cite{liang}
suffices for the disjunction-free fragments. We show by an example
why their replacement argument fails in the presence of disjunction.
For the full language we compare a designated substructure and its
context separately. This yields finitely many representative derivations
from which we construct a finite tense algebra refuting any given
underivable sequent. Decidability follows for both logics.
\keywords{Intuitionistic tense logic \and Sequent calculus \and Finite model property \and Decidability}
\end{abstract}

\section{Introduction}\label{intro}
In 1986 Ewald~\cite{ewald} introduced the intuitionistic tense logic
$\ikt$, with two pairs of adjoint operators, $\lozenge,\blacksquare$
and $\blacklozenge,\square$. To establish decidability he proposed
a filtration proof of the finite model property (FMP).

In his 1994 thesis Simpson~\cite[pp.~158--160]{simpson} analysed a
gap in this argument brought to his attention by Colin Stirling.
Ewald~\cite[p.~173]{ewald} assumed that closing the subformulae
of a formula under $\bot,\wedge,\vee$ and $\to$ gives only finitely
many formulae up to intuitionistic equivalence. The finiteness result
he cited concerns free distributive lattices. The free Heyting algebra
on even one generator is infinite. Simpson also explained why simply
retaining the subformulae would leave a gap. Ewald's proof of
Lemma~11 requires two theories agreeing on the chosen set to agree
on a formula of the form $(\alpha_1\wedge\cdots\wedge\alpha_m)\to
(\beta_1\vee\cdots\vee\beta_n)$. This formula need not be a subformula
of the input.

Simpson used cut-free labelled sequents to decide the intuitionistic
modal logic $\mathsf{IK}$ and its extensions by any
combination of $\mathrm{D},\mathrm{T}$ and $\mathrm{B}$
\cite[Theorem~7.3.1]{simpson}. For a fixed input his comparison of
sequents yields finitely many classes and rules out redundant branches.
He used the same comparison on contexts to prove the FMP
\cite[Theorem~8.2.1]{simpson}. As he observed on p.~146, transitivity
allows the box left and diamond right rules to move a formula
arbitrarily far down a branch, invalidating his depth bound.

For tense logic, Figallo and Pelaitay~\cite{figallo} gave an algebraic
axiomatization of $\ikt$ in 2014. Liang and Lin~\cite{liang}
used algebraic proof theory~\cite{cgt} to establish the FMP and
decidability of $\ist$, the disjunction-free fragment of $\ikt$.
They separated the two closure operations. First they closed the
subformulae and constants under $\wedge$ and $\to$. The resulting set
$T$ is finite up to interderivability by the local finiteness of
implicative semi-lattices~\cite{nw}. They then formed the set $T^*$
of finite disjunctions of members of $T$. An interpolation lemma
supplies representatives for the tense operations on $|T^*|$.
As observed in~\cite[Sect.~5]{liang}, the interpolation argument
breaks down when disjunction is allowed in the input.

Peng, Lin and Liang~\cite{peng} proved the FMP for weak intuitionistic
tense logic in 2021. In 2022 Ge~\cite{ge} proved it for an extension
with reflexivity, transitivity and additional De Morgan equations.
In 2024 Yu, Wang and Lin~\cite{ywl} established decidability for a
class $\mathsf{RS}$ of sequents of intuitionistic tense S4, including
the Horn sequents. In $\mathsf{RS}$ no disjunction occurs within the
scope of an implication or of either box~\cite[Sect.~3, Theorem~24]{ywl}.

Yu, Wang and Lin~\cite[p.~94]{ywl} left the general decision
problem for $\mathsf{IS4t}$ open. Their $\mathsf{IS4t}$ is $\vsfour$
in our notation. Both add $\square\alpha\to\square\square\alpha$
and $\square\alpha\to\alpha$, together with their black counterparts,
to $\ikt$. Can one decide whether $\alpha\Rightarrow\beta$ is
derivable for \emph{arbitrary} formulae $\alpha$ and $\beta$?
For instance, $\square(p\vee q)$ and $\blacklozenge r\to(p\vee q)$
are now allowed.

Two recent results concern related problems. Lyon~\cite[Theorem~4.20]{lyon}
obtained the FMP and decidability of $\ikt$ extended by any subset of
$\{\mathrm{T},\mathrm{B},\mathrm{D}\}$. These axioms do not include
transitivity. Girlando et al.~\cite{girlando} gave a decision procedure
for the intuitionistic modal logics $\mathsf{IK4}$ and $\mathsf{IS4}$.
In the tense case each diamond is left adjoint to the box of the
opposite direction.

We answer the question of~\cite[p.~94]{ywl} affirmatively and prove
the corresponding result for $\vfour$, where reflexivity is omitted.
For every underivable sequent $\Gamma\Rightarrow\alpha$ we obtain
a finite algebra and an assignment $\sigma$ with
$\sigma(f(\Gamma))\nleq\sigma(\alpha)$. Decidability follows by
enumerating proofs and finite counteralgebras in parallel
(Theorem~\ref{main} and Corollary~\ref{decision}).

Two difficulties arise. First, $\circ\alpha\sim\gamma$ in the sense
of~\cite[Definition~17]{liang} need not permit replacing $\circ\alpha$
by $\gamma$ in $\circ\alpha,\beta\Rightarrow\theta$ when disjunction is
present (Example~\ref{fork}). We therefore compare $\Delta$ and its
context $\Gamma[-]$ separately. Second, to deal with the unbounded
depth observed by Simpson, we count blocks of consecutive structural
operators of the same sign. Transitivity lets us lengthen a block
without changing this count. Lemmas~\ref{wq} and~\ref{rep} then give
finitely many representative derivations.

Sections~\ref{prelim} and~\ref{rules} introduce the algebras and
calculi. Section~\ref{free} treats the disjunction-free fragments.
For the full language, Sect.~\ref{full} proves the replacement lemma
and Sect.~\ref{quotient} establishes the FMP and decidability.
Section~\ref{conclusion} discusses the role of transitivity in the proof.

\section{Preliminaries}\label{prelim}
We follow the notation of Liang and Lin~\cite{liang}.

\begin{definition}[{\cite[Definition~1]{liang}}, cf.~{\cite{figallo}}]\label{algebra}
An intuitionistic tense algebra, or $\mathrm{IKt}$-algebra, is a structure
\[
 \alg=(A,\wedge,\vee,\to,\lozenge,\square,\blacklozenge,\blacksquare,0,1),
\]
where $(A,\wedge,\vee,\to,0,1)$ is a Heyting algebra and the four
unary operations satisfy the following conditions for all $a,b\in A$.
\begin{align}
 \square 1&=1 &\blacksquare 1&=1 \tag{t1}\\
 \square(a\wedge b)&=\square a\wedge\square b&
   \blacksquare(a\wedge b)&=\blacksquare a\wedge\blacksquare b \tag{t2}\\
 a&\le\blacksquare\lozenge a & a&\le\square\blacklozenge a \tag{t3}\\
 \lozenge 0&=0 & \blacklozenge 0&=0 \tag{t4}\\
 \lozenge(a\vee b)&=\lozenge a\vee\lozenge b&
 \blacklozenge(a\vee b)&=\blacklozenge a\vee\blacklozenge b \tag{t5}\\
 \lozenge\blacksquare a&\le a & \blacklozenge\square a&\le a \tag{t6}\\
 \lozenge(a\to b)&\le\square a\to\lozenge b&
 \blacklozenge(a\to b)&\le\blacksquare a\to\blacklozenge b .
 \tag{t7}\label{t7}
\end{align}
An $\mathrm{IKt4}$-algebra is an $\mathrm{IKt}$-algebra satisfying
\begin{equation}
 \lozenge\lozenge a\le\lozenge a\qquad\text{and}\qquad
 \blacklozenge\blacklozenge a\le\blacklozenge a . \tag{Tr}\label{four}
\end{equation}
An $\mathrm{IKtS4}$-algebra is a $\mathrm{IKt4}$-algebra satisfying
\begin{equation}
                 a\le\lozenge a\qquad\text{and}\qquad
                 a\le\blacklozenge a . \tag{T}\label{reflex}
\end{equation}
\end{definition}

Conditions (t1)--(t6) are equivalent to the two adjunctions
\begin{equation}\label{adj}
 \lozenge a\le b\ \text{ iff }\ a\le\blacksquare b,\qquad
 \blacklozenge a\le b\ \text{ iff }\ a\le\square b .
\end{equation}
Indeed (t2) and (t5) give monotonicity. Now apply (t3) and (t6).
Conversely, left adjoints preserve finite joins and right adjoints
preserve finite meets, and (t3) and (t6) are the units and counits.
Consequently~\eqref{four} is equivalent to
$\square a\le\square\square a$ and
$\blacksquare a\le\blacksquare\blacksquare a$.
Likewise~\eqref{reflex} is equivalent to $\square a\le a$ and
$\blacksquare a\le a$.

We shall often use the following equivalent form of~\eqref{t7}.
\begin{equation}\label{inter}
 x\wedge\lozenge y\le\lozenge(\blacklozenge x\wedge y),\qquad
 x\wedge\blacklozenge y\le\blacklozenge(\lozenge x\wedge y).
\end{equation}
For the first inequality put $a=\blacklozenge x$. Use
$y\le a\to(a\wedge y)$, $x\le\square a$ and~\eqref{t7}. Conversely,
put $x=\square a$ and $y=a\to b$ and use
$\blacklozenge\square a\le a$. Interchange the white and black
operators for the other inequality.

\begin{definition}\label{fap}
A logic has the \emph{finite model property} if every inequality
$\alpha\le\beta$ failing in an algebra for the logic fails in a
finite such algebra $\alg$ under some assignment $\sigma$, i.e.,
$\sigma(\alpha)\nleq\sigma(\beta)$. We use the term in this
algebraic sense throughout~\cite[Sect.~4]{liang}.
\end{definition}

An \emph{implicative semi-lattice} is a structure
$\mathcal S=(L,\le,\wedge,\to)$ in which $\wedge$ is meet and
$a\wedge b\le c$ iff $a\le b\to c$. A bounded implicative
semi-lattice with the four operators satisfying (t1)--(t7) except
(t5) is a tense implicative semi-lattice, or $\mathrm{ISt}$-algebra. The
reduct of an $\mathrm{IKt}$-algebra obtained by omitting $\vee$ is such
an algebra. As in~\cite{liang}, we use $\mathbf{IKt}$ and $\mathbf{ISt}$
for the algebraic classes and $\ikt$ and $\ist$ for their logics.
We use the same convention for the extensions. Their disjunction-free
fragments are denoted by $\mathsf{ISt4}$ and $\mathsf{IStS4}$.

\begin{proposition}[{\cite[Theorem~2.1]{nw}}]\label{LF}
Every finitely generated implicative semi-lattice is finite.
\end{proposition}

\section{Sequent Calculi and Cut Elimination}\label{rules}
\begin{definition}[{\cite[Definitions~5 and~6]{liang}}]
Fix a denumerable set $\vari$ of propositional variables. For
$p\in\vari$, the sets $\mathcal F$ of formulae and $\mathcal{FS}$ of
structures are given by
\[
\begin{aligned}
\mathcal F\ni\alpha &::=p\mid\top\mid\bot\mid
 \alpha_1\wedge\alpha_2\mid\alpha_1\vee\alpha_2\mid\alpha_1\to\alpha_2\\
 &\phantom{{}::={}}\mid\lozenge\alpha\mid\square\alpha
              \mid\blacklozenge\alpha\mid\blacksquare\alpha,\\
\mathcal{FS}\ni\Gamma &::=\alpha\mid\Gamma_1,\Gamma_2
                                  \mid\circ\Gamma\mid\bullet\Gamma .
\end{aligned}
\]
Write $\Sub(\alpha)$ for the set of subformulae of $\alpha$ and
$\md(\alpha)$ for the largest number of nested tense operators in
$\alpha$. Let $\sfm(T)$ denote the structures over $T\subseteq\mathcal F$.
A sequent is of the form $\Gamma\Rightarrow\alpha$. A context
$\Gamma[-]$ is a structure with a designated position $[-]$.
Filling this position with $\Delta$ gives $\Gamma[\Delta]$. In
$f(\Gamma)$ the structural operations comma, $\circ$ and $\bullet$
are replaced by $\wedge,\lozenge$ and $\blacklozenge$, respectively.
We write $\models_{\alg}\Gamma\Rightarrow\alpha$ if
$\sigma(f(\Gamma))\le\sigma(\alpha)$ for every assignment $\sigma$
in $\alg$.
\end{definition}

\begin{definition}\label{calc}
The rules of $\calct$ are those of~\cite[Definition~7]{liang},
displayed below with $i\in\{1,2\}$.
\end{definition}
\noindent\emph{Axiom and constant rules.}
\[
 \mathrm{(Id)}\ \alpha\Rightarrow\alpha\qquad
 \rulepair{\Gamma[\top]\Rightarrow\beta}{\Gamma[\Delta]\Rightarrow\beta}{\top}
 \qquad\rulepair{\Delta\Rightarrow\bot}{\Gamma[\Delta]\Rightarrow\alpha}{\bot}
\]
\noindent\emph{Connective rules.}
\[
\begin{array}{@{}cc@{}}
\rulepair{\Gamma[\alpha_1,\alpha_2]\Rightarrow\beta}
{\Gamma[\alpha_1\wedge\alpha_2]\Rightarrow\beta}{\wedge L}&
\rulepair{\Gamma_1\Rightarrow\alpha_1\quad\Gamma_2\Rightarrow\alpha_2}
{\Gamma_1,\Gamma_2\Rightarrow\alpha_1\wedge\alpha_2}{\wedge R}\\[5pt]
\rulepair{\Gamma[\alpha_1]\Rightarrow\beta\quad\Gamma[\alpha_2]\Rightarrow\beta}
{\Gamma[\alpha_1\vee\alpha_2]\Rightarrow\beta}{\vee L}&
\rulepair{\Gamma\Rightarrow\alpha_i}{\Gamma\Rightarrow\alpha_1\vee\alpha_2}{\vee R}\\[5pt]
\rulepair{\Delta\Rightarrow\alpha_1\quad\Gamma[\alpha_2]\Rightarrow\beta}
{\Gamma[\Delta,\alpha_1\to\alpha_2]\Rightarrow\beta}{\to L}&
\rulepair{\alpha_1,\Gamma\Rightarrow\alpha_2}{\Gamma\Rightarrow\alpha_1\to\alpha_2}{\to R}\\[5pt]
\rulepair{\Gamma[\circ\alpha]\Rightarrow\beta}{\Gamma[\lozenge\alpha]\Rightarrow\beta}{\lozenge L}&
\rulepair{\Gamma\Rightarrow\alpha}{\circ\Gamma\Rightarrow\lozenge\alpha}{\lozenge R}\\[5pt]
\rulepair{\Gamma[\bullet\alpha]\Rightarrow\beta}{\Gamma[\blacklozenge\alpha]\Rightarrow\beta}{\blacklozenge L}&
\rulepair{\Gamma\Rightarrow\alpha}{\bullet\Gamma\Rightarrow\blacklozenge\alpha}{\blacklozenge R}\\[5pt]
\rulepair{\Gamma[\alpha]\Rightarrow\beta}{\Gamma[\circ\blacksquare\alpha]\Rightarrow\beta}{\blacksquare L}&
\rulepair{\circ\Gamma\Rightarrow\alpha}{\Gamma\Rightarrow\blacksquare\alpha}{\blacksquare R}\\[5pt]
\rulepair{\Gamma[\alpha]\Rightarrow\beta}{\Gamma[\bullet\square\alpha]\Rightarrow\beta}{\square L}&
\rulepair{\bullet\Gamma\Rightarrow\alpha}{\Gamma\Rightarrow\square\alpha}{\square R}
\end{array}
\]
\noindent\emph{Structural and Cut rules.}
\[
\begin{array}{@{}cc@{}}
\rulepair{\Gamma[\Delta_1,(\Delta_2,\Delta_3)]\Rightarrow\beta}
{\Gamma[(\Delta_1,\Delta_2),\Delta_3]\Rightarrow\beta}{\mathrm{As}_1}&
\rulepair{\Gamma[(\Delta_1,\Delta_2),\Delta_3]\Rightarrow\beta}
{\Gamma[\Delta_1,(\Delta_2,\Delta_3)]\Rightarrow\beta}{\mathrm{As}_2}\\[5pt]
\rulepair{\Gamma[\Delta_1,\Delta_2]\Rightarrow\beta}
{\Gamma[\Delta_2,\Delta_1]\Rightarrow\beta}{\mathrm{Ex}}&
\rulepair{\Gamma[\Delta_i]\Rightarrow\beta}{\Gamma[\Delta_1,\Delta_2]\Rightarrow\beta}{\mathrm{Wk}}\\[5pt]
\rulepair{\Gamma[\alpha,\alpha]\Rightarrow\beta}{\Gamma[\alpha]\Rightarrow\beta}{\mathrm{Conf}}&
\rulepair{\Delta\Rightarrow\alpha\quad\Gamma[\alpha]\Rightarrow\beta}{\Gamma[\Delta]\Rightarrow\beta}{\mathrm{Cut}}\\[5pt]
\rulepair{\Gamma[\circ\Delta_1,\circ\Delta_2]\Rightarrow\beta}
{\Gamma[\circ(\Delta_1,\Delta_2)]\Rightarrow\beta}{\mathrm{Con}_\circ}&
\rulepair{\Gamma[\bullet\Delta_1,\bullet\Delta_2]\Rightarrow\beta}
{\Gamma[\bullet(\Delta_1,\Delta_2)]\Rightarrow\beta}{\mathrm{Con}_\bullet}\\[5pt]
\rulepair{\Gamma[\circ(\bullet\Delta_1,\Delta_2)]\Rightarrow\beta}
{\Gamma[\Delta_1,\circ\Delta_2]\Rightarrow\beta}{\mathrm{Wk}_\circ}&
\rulepair{\Gamma[\bullet(\circ\Delta_1,\Delta_2)]\Rightarrow\beta}
{\Gamma[\Delta_1,\bullet\Delta_2]\Rightarrow\beta}{\mathrm{Wk}_\bullet}
\end{array}
\]
As in~\cite[Lemma~20]{liang}, $\star\in\{\circ,\bullet\}$.
When both signs are needed, $\br$ denotes the other one.
For $\calcf$ add the two instances of $(4_\star)$, and for $\calcs$
add both $(4_\star)$ and $(\mathrm T_\star)$, cf.~\cite[Sect.~2]{ywl}.
\[
 \rulepair{\Gamma[\star\Delta]\Rightarrow\beta}
 {\Gamma[\star\star\Delta]\Rightarrow\beta}{4_\star}
 \qquad
 \rulepair{\Gamma[\star\Delta]\Rightarrow\beta}
 {\Gamma[\Delta]\Rightarrow\beta}{\mathrm T_\star}
\]
Deleting $(\vee L)$ and $(\vee R)$ and restricting the language gives
$\mathsf{GISt}$, $\mathsf{GISt4}$ and $\mathsf{GIStS4}$,
respectively. We write $\vdash_{\G}\Gamma\Rightarrow\beta$ for
derivability in $\G$, and $\vdash_{\G}\alpha\Leftrightarrow\beta$
for derivability in both directions. Unless otherwise indicated,
$\G$ is either $\calcf$ or $\calcs$.

\begin{theorem}\label{complete}
$\der\Gamma\Rightarrow\alpha$ iff $\models_{\alg}\Gamma\Rightarrow\alpha$
for every algebra $\alg$ of the corresponding class.
\end{theorem}
\begin{proof}
For soundness, each antecedent context induces a monotone map
preserving zero and binary joins. The rules $(\mathrm{Wk}_\circ)$
and $(\mathrm{Wk}_\bullet)$ follow from~\eqref{inter}. The two
contraction rules for structural operators follow from monotonicity.
The additional rules follow from~\eqref{four} and~\eqref{reflex}.

For completeness put $|\alpha|=\{\beta:\der\alpha\Leftrightarrow\beta\}$,
as in~\cite[Theorem~9]{liang}. Order these classes by derivability.
On the left $\Delta$ may be interchanged with $f(\Delta)$ by the left
rules and cut with $\Delta\Rightarrow f(\Delta)$. The propositional
rules give the Heyting operations. In particular,
\[
 \der\alpha,\beta\Rightarrow\gamma\quad\text{iff}\quad
 \der\alpha\Rightarrow\beta\to\gamma .
\]
For the first adjunction of~\eqref{adj}, cut
$\circ\alpha\Rightarrow\lozenge\alpha$ into
$\lozenge\alpha\Rightarrow\beta$ and apply $(\blacksquare R)$.
Conversely, cut $\alpha\Rightarrow\blacksquare\beta$ into
$\circ\blacksquare\beta\Rightarrow\beta$ and apply $(\lozenge L)$.
These universal properties make the operations well defined.
For~\eqref{t7} derive
\[
 \frac{\displaystyle
   \frac{\displaystyle
    \frac{\alpha,\alpha\to\beta\Rightarrow\beta}
         {\bullet\square\alpha,\alpha\to\beta\Rightarrow\beta}\ (\square L)}
        {\circ(\bullet\square\alpha,\alpha\to\beta)\Rightarrow\lozenge\beta}\ (\lozenge R)}
      {\square\alpha,\circ(\alpha\to\beta)\Rightarrow\lozenge\beta}
        \ (\mathrm{Wk}_\circ).
\]
Apply $(\to R)$ and $(\lozenge L)$. For~\eqref{four} apply
$(4_\circ)$ to $\circ\alpha\Rightarrow\lozenge\alpha$ and use
$(\lozenge L)$ twice. For~\eqref{reflex} use $(\mathrm T_\circ)$
on the same initial sequent. Simultaneous interchange of
$\circ,\bullet$, of $\lozenge,\blacklozenge$ and of
$\square,\blacksquare$ gives the other cases. The assignment
$\sigma(p)=|p|$ refutes each underivable sequent.\qed
\end{proof}

\begin{lemma}\label{con}
Contraction of an arbitrary structure is admissible without cut.
\end{lemma}
\begin{proof}
Use $(\mathrm{Conf})$ on formulae. Regroup two copies of a comma
pair and contract the components by induction. For two copies of
$\star\Delta$ apply $(\mathrm{Con}_\star)$ and contract inside
the resulting structure.\qed
\end{proof}

\begin{theorem}[Cut elimination]\label{ce}
Cut is admissible in the cut-free parts of the four calculi.
\end{theorem}
\begin{proof}
For the two permutations of a non-principal cut we refer to
Wang et al.~\cite[proof of Theorem~12, cases~(1) and~(2)]{wzpl}.
For the tense rules and contraction we use the induction of
Liang and Lin~\cite[Theorem~11]{liang}, with Lemma~\ref{con}
for the contracted copies. It remains to check $(4_\star)$
and $(\mathrm T_\star)$.

Both rules change only the structure of the antecedent and preserve
each formula occurrence. If either rule ends the derivation of
$\Delta\Rightarrow\alpha$, cut its premise with
$\Gamma[\alpha]\Rightarrow\beta$ and reapply the rule inside
$\Gamma[-]$. If it ends the derivation of $\Gamma[\alpha]\Rightarrow\beta$,
cut at the corresponding occurrence in its premise and reapply the
rule with $\Delta$ in place of $\alpha$. In each case the cut formula
is unchanged and the height of the relevant derivation decreases.
There is no new principal case.\qed
\end{proof}

\begin{corollary}[Subformula property and conservativity]\label{cons}
Every derivable sequent has a proof using only subformulae of the end
sequent and possibly the constants. On disjunction-free sequents each
full calculus is conservative over its disjunction-free fragment.
\end{corollary}
\begin{proof}
Read a cut-free derivation upwards. Apart from the two constant
rules every formula in a premise is a subformula of a formula in
the conclusion. In particular no disjunction rule can occur in a
cut-free proof of a disjunction-free sequent.\qed
\end{proof}

\section{The Disjunction-Free Fragments}\label{free}
Given a disjunction-free sequent $\alpha\Rightarrow\beta$, put
\[
 F=\Sub(\alpha)\cup\Sub(\beta)\cup\{\bot,\top\}.
\]
A structural antecedent may first be translated by $f$. Following
\cite[Sect.~4]{liang}, let $T$ be the closure of $F$ under $\wedge$
and $\to$, and let $T^*$ consist of finite disjunctions of elements
of $T$. We allow singleton disjunctions and write $\bot$ for the
empty disjunction. Until the last step we work in the full calculus $\G$.

\begin{lemma}[Interpolation, cf. {\cite[Lemma~16]{liang}}]\label{int}
Let $\Gamma\in\sfm(T)$ and $\theta\in T^*$. If
$\der\Gamma\Rightarrow \theta$, then for some $\gamma\in T$,
\[
        \der\Gamma\Rightarrow \gamma\qquad\text{and}\qquad
        \der \gamma\Rightarrow \theta .
\]
\end{lemma}
\begin{proof}
Induct on the height of a cut-free derivation. For $\theta\in T$ take $\theta$.
Otherwise $\theta$ is a disjunction. For $(\vee R)$ use the interpolant of
the premise and compose the second derivation with the injection.
The case $(\vee L)$ is excluded since $T$ is disjunction-free. For
$(\to L)$ take the interpolant of the second premise and repeat
$(\to L)$ with the original first premise. For $(\bot)$ take $\bot$.
The remaining left and structural rules are repeated with the
interpolant as succedent. This includes $(4_\star)$ and
$(\mathrm T_\star)$, whose premises still have antecedents in
$\sfm(T)$.\qed
\end{proof}

\begin{definition}\label{ordinary}
For $\Delta,\Pi\in\sfm(T^*)$ put $\Delta\le\Pi$ if for all $\theta\in T^*$
\[
            \der\Pi\Rightarrow \theta\quad\Longrightarrow\quad
            \der\Delta\Rightarrow \theta.
\]
Write $\Delta\sim\Pi$ for mutual comparison. On $T^*$ this is
interderivability, by identity and cut. Write $\cls \alpha$ for the class
$\{\Delta\in\sfm(T^*):\alpha\sim\Delta\}$, and
$|X|=\{\cls \alpha:\alpha\in X\}$ for $X=T,T^*$.
\end{definition}

\begin{lemma}\label{finiteT}
The sets $|T|$ and $|T^*|$ are finite.
\end{lemma}
\begin{proof}
The classes of $T$ form the implicative semi-lattice generated by
the classes of $F$ in the Lindenbaum algebra of
Theorem~\ref{complete}. Apply Proposition~\ref{LF}. Finite joins of
these classes yield at most $2^{\#|T|}$ classes.\qed
\end{proof}

For each of $T$ and $T^*$ choose one formula in each class.
Denote the resulting finite sets by $E(T)$ and $E(T^*)$,
respectively. For $\alpha=\bigvee_i \alpha_i$ and $\beta=\bigvee_j \beta_j$ with $\alpha_i,\beta_j\in T$, let
$\alpha\wedge^* \beta=\bigvee_{i,j}(\alpha_i\wedge \beta_j)$. The latter belongs to
$T^*$ and is interderivable with $\alpha\wedge \beta$. Indeed cut with the
injections to split a disjunction on the left, and apply $(\wedge L)$
and $(\vee L)$ to reassemble the premises.

\begin{lemma}[Replacement, cf. {\cite[Lemmas~20--22]{liang}}]\label{replace}
For each $\alpha\in T^*$ there is a $\gamma\in T^*$ such that $\star \alpha\sim \gamma$.
For any such $\gamma$ and $\beta,\theta\in T^*$,
\[
           \der\star \alpha,\beta\Rightarrow \theta
           \quad\Longrightarrow\quad
           \der \gamma,\beta\Rightarrow \theta .
\]
\end{lemma}
\begin{proof}
For $\alpha_i\in T$ choose an interpolant for every $T^*$-consequence
of $\star \alpha_i$. Conjoin one member of $E(T)$ from each resulting class. By
Lemma~\ref{finiteT} this gives a formula $\gamma_i\in T$. Conjunction right
and contraction give $\star \alpha_i\Rightarrow \gamma_i$, and projections and
cut give $\gamma_i\Rightarrow \theta$ for each of the consequences. Splitting
and reassembling $\alpha$ gives $\star \alpha\sim\bigvee_i \gamma_i$.

For the second assertion, split $\alpha,\beta$ and use Lemma~\ref{int} to obtain
$\delta_{ij}\in T$ such that
\[
     \der\star \alpha_i,\beta_j\Rightarrow \delta_{ij},
       \qquad \der \delta_{ij}\Rightarrow \theta .
\]
By $(\to R)$, $\der\star \alpha_i\Rightarrow \beta_j\to \delta_{ij}$.
Since $\beta_j\to \delta_{ij}\in T$, it follows that
$\der \gamma_i\Rightarrow \beta_j\to \delta_{ij}$. Implication left and cut yield
$\gamma_i,\beta_j\Rightarrow \theta$. Apply disjunction left to both arguments and
cut with $\gamma\Rightarrow\bigvee_i \gamma_i$.\qed
\end{proof}

\begin{definition}[Quotient algebra, cf.~{\cite[Definition~23]{liang}}]\label{defQ}
The quotient algebra of $T^*$ is
\[
 \quot=(|T^*|,\wedge^*,\vee,\to,\lozenge,\blacklozenge,
 \square,\blacksquare,0,1).
\]
With $a=\cls\alpha$ and $b=\cls\beta$ put
\begin{equation}\label{max}
\begin{aligned}
 a\wedge^* b&=\cls{\alpha\wedge^*\beta},&
 a\vee b&=\cls{\alpha\vee\beta},\\
 0&=\cls\bot,&1&=\cls\top,\\
 \lozenge a&=\cls\gamma\quad(\gamma\sim\circ\alpha),&
 \blacklozenge a&=\cls\delta\quad(\delta\sim\bullet\alpha),\\
 \square b&=\bigvee\{u:\blacklozenge u\le b\},&
 \blacksquare b&=\bigvee\{u:\lozenge u\le b\},\\
 a\to b&=\bigvee\{u:u\wedge^* a\le b\}.&&
\end{aligned}
\end{equation}
Here $u$ ranges over $|T^*|$. The order is given by
$a\le b$ iff $a\wedge^* b=a$, equivalently
$\der\alpha\Rightarrow\beta$.
\end{definition}

\begin{lemma}\label{laws}
$\quot$ is a finite intuitionistic tense algebra.
\end{lemma}
\begin{proof}
The bounded distributive lattice operations are inherited. Equivalent
arguments are interchangeable by cut. Lemma~\ref{replace} gives the
diamond representatives, and splitting disjunctions on the left shows
that the diamonds preserve binary joins. The rule $(\bot)$ gives
preservation of zero. Thus by distributivity and additivity the joins
in~\eqref{max} define the required right adjoints.

For~\eqref{inter}, put $x=\cls\alpha$ and $y=\cls\beta$.
Choose $\gamma\sim\bullet\alpha$ and
$\delta\sim\circ(\gamma,\beta)$ in $T^*$. The latter choice uses
$\gamma\wedge^*\beta$ and antecedent translation. Cut
$\bullet\alpha\Rightarrow\gamma$ into
$\circ(\gamma,\beta)\Rightarrow\delta$. By $(\mathrm{Wk}_\circ)$
we have $\alpha,\circ\beta\Rightarrow\delta$.
Lemma~\ref{replace} permits replacement of $\circ\beta$ alongside
$\alpha$. Thus $x\wedge^*\lozenge y\le
\lozenge(\blacklozenge x\wedge^*y)$. The other inequality uses
$(\mathrm{Wk}_\bullet)$.\qed
\end{proof}

It remains to verify transitivity. The inference from
$\star \alpha\sim \gamma$ to $\star\star \alpha\sim\star \gamma$ would presume
replacement under a further structural operator. We give a separate
argument which avoids this assumption.

\begin{theorem}\label{exact}
The quotient $\quot$ of Definition~\ref{defQ} belongs to
$\mathbf{IKt4}$ for $\G=\calcf$ and to $\mathbf{IKtS4}$ for
$\G=\calcs$.
\end{theorem}
\begin{proof}
Finiteness and (t1)--(t7) follow from Lemmas~\ref{finiteT}
and~\ref{laws}. In the reflexive case apply $(\mathrm T_\circ)$ to
$\circ\alpha\Rightarrow\gamma$ with $\gamma\sim\circ\alpha$.
It follows that $\cls\alpha\le\cls\gamma=\lozenge\cls\alpha$.
The other inequality in~\eqref{reflex} follows by $(\mathrm T_\bullet)$.

To verify~\eqref{four} consider the following operations on the same
lattice. We use $\wedge^*$ for its meet as in~\eqref{max}.
\[
\begin{aligned}
 \lozenge^+a&=\bigvee_{k\ge1}\lozenge^k a,&
 \blacklozenge^+a&=\bigvee_{k\ge1}\blacklozenge^k a,\\
 \square^+b&=\bigvee\{u:\blacklozenge^+u\le b\},&
 \blacksquare^+b&=\bigvee\{u:\lozenge^+u\le b\}.
\end{aligned}
\]
The joins exist by finiteness. Additivity gives preservation of
finite joins and $\lozenge^+\lozenge^+\le\lozenge^+$, and similarly
for $\blacklozenge^+$. Reflexivity, when present, persists. For $k\ge1$,
\[
 x\wedge^*\lozenge^k y\le
           \lozenge^k(\blacklozenge^k x\wedge^* y).
\]
The first case is~\eqref{inter}. For the step use~\eqref{inter} on
$x,\lozenge^ky$ and apply induction inside $\lozenge$ to
$\blacklozenge x,y$. Take joins and enlarge each inner
$\blacklozenge^k$ to $\blacklozenge^+$. Together with the
symmetric argument this proves~\eqref{inter} for the new operations.
Thus the auxiliary algebra is sound for $\G$.

We evaluate the generators in this algebra, assigning $p$ its class
for $p\in F$. The lattice operations are unchanged. If
$\alpha\to\beta\in T$, its class already solves the residual problem
in the whole Lindenbaum algebra, hence also in $\quot$.

Let $\lozenge\alpha\in F$, $a=\cls\alpha$ and
$b=\cls{\lozenge\alpha}$. By the diamond rules
$\circ\alpha\sim\lozenge\alpha$, whence $\lozenge a=b$.
The following derivation gives $\lozenge b\le b$.
\[
 \frac{\displaystyle
   \frac{\circ\alpha\Rightarrow\lozenge\alpha}
        {\circ\circ\alpha\Rightarrow\lozenge\alpha}\ (4_\circ)}
      {\circ\lozenge\alpha\Rightarrow\lozenge\alpha}\ (\lozenge L)
\]
Hence $\lozenge^+a=b$. For $\square\alpha\in F$ put $b=\cls{\square\alpha}$.
By $(\square L)$ we have $\blacklozenge b\le a$. Moreover,
\[
 \frac{\displaystyle
    \frac{\bullet\square\alpha\Rightarrow\alpha}
         {\bullet\bullet\square\alpha\Rightarrow\alpha}\ (4_\bullet)}
      {\bullet\square\alpha\Rightarrow\square\alpha}\ (\square R)
\]
gives $\blacklozenge b\le b$. Thus $\blacklozenge^+b\le a$.
Conversely, if $\blacklozenge^+\cls\gamma\le a$, then
$\blacklozenge\cls\gamma\le a$. The representative property gives
$\der\bullet\gamma\Rightarrow\alpha$. Apply $(\square R)$ to obtain
$\cls\gamma\le b$. Hence $\square^+a=b$. The black operators are
treated by interchanging the colours.

Every member of $T$, and then of $T^*$, therefore has its original
class as value in the auxiliary algebra. Now let $\alpha\in T^*$ and
choose $\gamma\in T^*$ with $\circ\alpha\sim\gamma$. By identity,
$\der\circ\alpha\Rightarrow\gamma$. Evaluating this sequent in the
auxiliary algebra gives
\[
           \lozenge^+\cls\alpha\le\cls\gamma=\lozenge\cls\alpha.
\]
The converse follows by taking $k=1$. The same applies to the black
diamond. By uniqueness of right adjoints,
\[
 \lozenge^+=\lozenge,\quad\blacklozenge^+=\blacklozenge,\quad
 \square^+=\square,\quad\blacksquare^+=\blacksquare .
\]
This proves~\eqref{four} for the original quotient.\qed
\end{proof}

\begin{corollary}\label{freecor}
The disjunction-free fragments $\mathsf{ISt4}$ and $\mathsf{IStS4}$
have the FMP and are decidable.
\end{corollary}
\begin{proof}
By Corollary~\ref{cons} an underivable sequent remains underivable
in $\G$. The assignment of Theorem~\ref{exact} gives
$\sigma(\alpha)=\cls\alpha\nleq\cls\beta=\sigma(\beta)$ in $\quot$.
Omitting $\vee$ gives the desired finite counteralgebra $\alg$.
Enumerate proofs and finite counteralgebras in parallel.\qed
\end{proof}

\section{Interpolation in the Presence of Disjunction}\label{full}
Let the input now be arbitrary. Use the same $F,T,T^*$ as in Section~\ref{free}. Here a member of $F$ can contain a disjunction. We first close under $\wedge,\to$ and only then form finite joins. There is no iteration of these two closure steps. Thus the proof of Lemma~\ref{finiteT} still gives finitely many formula classes. It does not assert local finiteness of Heyting algebras.

\subsection{Failure of Replacement by Formulae}
The two premises of $(\vee L)$ can give different interpolants in Lemma~\ref{int}. Their disjunction need only belong to $T^*$. The corresponding implication $\beta_j\to\delta_{ij}$ used in Lemma~\ref{replace} may then lie outside $T^*$. The next example shows that the actual replacement can fail.

\begin{example}\label{fork}
Generate $T$ from the subformulae of
\[
 \eta=\blacklozenge x\to(p\vee q),\quad\lozenge p,\quad\lozenge q
\]
and the constants. Put $\theta=\lozenge p\vee\lozenge q$. Let $\gamma$ be the conjunction, distributed by $\wedge^*$, of one representative of every class of $T^*$ following from $\circ\eta$. Then $\circ\eta\sim \gamma$ by Definition~\ref{ordinary} and conjunction right with contraction, yet
\begin{equation}
            \der\circ\eta,x\Rightarrow \theta,\qquad
            \nder \gamma,x\Rightarrow \theta .                       \label{obstruction}
\end{equation}
For the first assertion, use $x\le\square\blacklozenge x$ and~\eqref{t7} to obtain
\[
 x\wedge\lozenge\eta
 \le \square\blacklozenge x\wedge\lozenge(\blacklozenge x\to(p\vee q))
 \le \lozenge(p\vee q)=\theta .
\]
Apply Theorem~\ref{complete}.

To prove the second assertion we use two algebras with the same
Heyting reduct $L\times L$. The five elements of $L$ are
$0,u,v,c,1$, where $u,v$ are incomparable, $u\wedge v=0$,
$u\vee v=c$ and $c<1$. For $k=1,c$ put
\[
 d_\circ(s,t)=(k\wedge t,0),\qquad
 d_\bullet(s,t)=(0,k\wedge s).
\]
For $\vfour$ take $\lozenge=d_\circ$ and
$\blacklozenge=d_\bullet$. For $\vsfour$ take
$\lozenge a=a\vee d_\circ a$ and
$\blacklozenge a=a\vee d_\bullet a$. In both cases take
$\blacksquare$ and $\square$ to be the respective right adjoints.
They exist by additivity and finiteness.

We have $d_\circ^2 a=d_\bullet^2 a=0$ and
\[
 a\wedge d_\circ b=d_\circ(d_\bullet a\wedge b),\qquad
 a\wedge d_\bullet b=d_\bullet(d_\circ a\wedge b).
\]
For the first identity both sides equal $(a_1\wedge k\wedge b_2,0)$.
These identities give~\eqref{four} and~\eqref{inter}. On adjoining
the identity map the new diamonds are idempotent and
satisfy~\eqref{reflex}. For~\eqref{inter} use
$a\wedge\lozenge b=(a\wedge b)\vee d_\circ(d_\bullet a\wedge b)$
and bound both terms by $\lozenge(\blacklozenge a\wedge b)$.
The other case is symmetric.

In both algebras assign $(0,u)$ to $p$ and $(0,v)$ to $q$.
Assign $(c,0)$ to $x$ for $k=1$ and $(1,0)$ for $k=c$. Denote the
first coordinate of the value of $\alpha$ by $v_k(\alpha)$. Direct calculation
gives, for either logic,
\[
\setlength{\arraycolsep}{7pt}
\begin{array}{@{}ccccccc@{}}
\toprule
 &x & p\vee q & \lozenge p &\lozenge q &
              \lozenge\eta & \theta\\\midrule
 v_1 & c & 0 & u & v & 1 & c\\
 v_c & 1 & 0 & u & v & c & c\\\bottomrule
\end{array}
\]
For $\lozenge\eta$ note that the second coordinates of $\blacklozenge x$
and $p\vee q$ are both $c$, so the second coordinate of $\eta$
is $1$. Its first coordinate is $1$ for $\vfour$ and $0$ for
$\vsfour$. Hence $v_k(\lozenge\eta)=k$ in both cases.

Let $\pi$ send $c$ to $1$ and fix the other elements of $L$.
This map preserves meets and implication. For the latter, $s\to t$
is $1$ if $s\le t$, $v$ if $(s,t)=(u,0)$, $u$ if $(s,t)=(v,0)$,
and $t$ otherwise. Applying $\pi$ creates just one new comparison,
namely $\pi(1)\le\pi(c)$, and $\pi(1\to c)=1$ as required.
The map does not preserve $u\vee v$.

We have $v_c(\alpha)=\pi(v_1(\alpha))$ for each generator of $T$.
In particular the first coordinate of $\blacklozenge x$ is $0$ for $\vfour$
and that of $x$ for $\vsfour$. Thus induction under $\wedge,\to$
gives the equality for every $\alpha\in T$. Since
$\der\circ\eta\Rightarrow \gamma$, we have $v_1(\gamma)=1$. Write $\gamma$ as
a finite join of members of $T$. Every element strictly below $1$
is at most $c$, so some disjunct has first coordinate $1$.
It still has first coordinate $1$ for $k=c$. Hence
\[
                v_c(\gamma\wedge x)=1\not\le c=v_c(\theta).
\]
This proves~\eqref{obstruction}. Likewise a member of $T$ interpolating
between $\circ(p\vee q)$ and $\theta$ would have first coordinate $c$ for
$k=c$, whereas $c$ is outside the image of $\pi$.
\end{example}

If we used Definition~\ref{defQ} on these formula classes alone, the
diamond of $\eta$ would be $\cls \gamma$. The values of $\blacklozenge x$, $p\vee q$
and their implication are already present, and the diamond of $p\vee q$
would be $\cls\theta$. The unit and~\eqref{t7} would force
$\cls \gamma\wedge^*\cls x\le\cls\theta$, contradicting~\eqref{obstruction}.
This explains the need to test the surrounding antecedent.

\subsection{Occurrences of Structures}

For the rest of the paper we extend the notation to record a
position in an antecedent. All structures still use comma, $\circ$
and $\bullet$. Fix a finite, subformula-closed set $E$ containing $\top,\bot$, and a
number $d\ge0$. One can take $E=F$ for a single input. To cover
$T^*$ simultaneously we shall take the subformulae of a finite set of
representatives for $|T^*|$ in Sect.~\ref{quotient}. This use of
literal formulae avoids any choice of representatives during an inference.

A structure $\Lambda\in\sfm(E)$ is viewed as a finite rooted tree. Comma
puts entries at the same position, and each occurrence of $\star$
introduces a child joined to its parent by a $\star$-edge. The local
entries at each position form a subset of $E$. Order and repetition
are immaterial by exchange, weakening and Lemma~\ref{con}. We omit local occurrences of $\top$. An empty product denotes $\top$, which may be inserted and deleted next to
another entry. For deletion replace $\top$ by that entry by the
constant rule and contract.

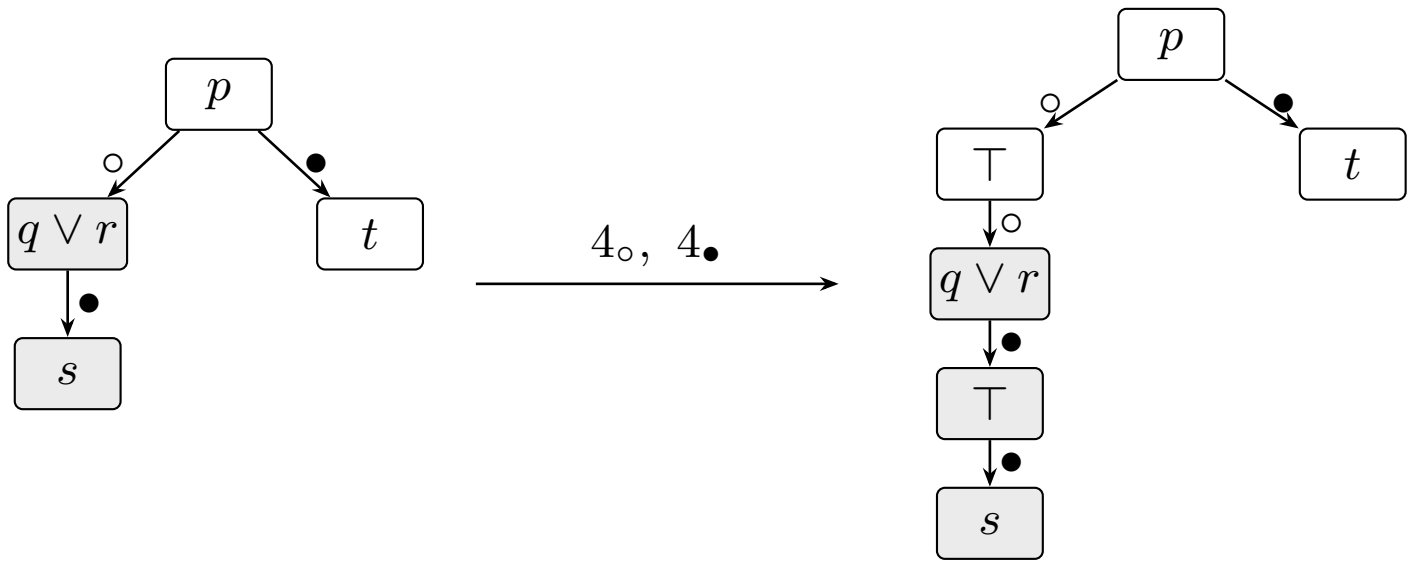
\begin{figure}[t]
\centering
\begin{tikzpicture}[x=1cm,y=.66cm,
 node/.style={rounded corners=1.5pt,draw,minimum width=.7cm,minimum height=4.7mm,inner sep=1.6pt,font=\small},
 path/.style={-{Stealth[length=1.25mm]},line width=.5pt},
 sign/.style={midway,right,inner sep=1.5pt,font=\small}]
\node[node] (a) at (0,0) {$p$};
\node[node,fill=black!8] (b) at (-1,-1.4) {$q\vee r$};
\node[node] (c) at (1,-1.4) {$t$};
\node[node,fill=black!8] (d) at (-1,-2.8) {$s$};
\draw[path] (a)--node[midway,left]{$\circ$}(b);
\draw[path] (a)--node[sign]{$\bullet$}(c);
\draw[path] (b)--node[sign]{$\bullet$}(d);
\node[node] (e) at (6.3,.5) {$p$};
\node[node] (f) at (5.1,-.7) {$\top$};
\node[node] (g) at (7.5,-.7) {$t$};
\node[node,fill=black!8] (h) at (5.1,-1.9) {$q\vee r$};
\node[node,fill=black!8] (i) at (5.1,-3.1) {$\top$};
\node[node,fill=black!8] (j) at (5.1,-4.3) {$s$};
\draw[path] (e)--node[midway,left]{$\circ$}(f);
\draw[path] (e)--node[sign]{$\bullet$}(g);
\draw[path] (f)--node[sign]{$\circ$}(h);
\draw[path] (h)--node[sign]{$\bullet$}(i);
\draw[path] (i)--node[sign]{$\bullet$}(j);
\draw[path] (1.7,-1.9)--node[above,font=\small]{$4_\circ,\ 4_\bullet$}(4.1,-1.9);
\end{tikzpicture}
\caption{The grey vertices form the designated substructure. One application
of $4_\circ$ enlarges the context and one of $4_\bullet$ enlarges the
substructure. The two trees have the same bound on blocks.}\label{branches}
\end{figure}

Let $o$ be the root of $\Lambda$. Reading an edge downwards gives its sign,
and reading it upwards gives the opposite sign. A \emph{block} is a
maximal nonempty series of equal signs. The level of a position $x$
is the number of blocks on the path from $o$ to $x$. Write
$\mathcal K_d$ for the trees in which every position has level at most
$d$. For example the structures in Fig.~\ref{branches} belong to
$\mathcal K_2$. In general
\[
       p,\circ^m(q\vee r,\bullet^n s),\bullet t
       \qquad(m,n\ge1)
\]
has height $m+n$ and greatest level two.

Write $xR_\star^\Lambda y$ when the simple path from $x$ to $y$ is nonempty
and all its signs, read from $x$, are $\star$. For $\calcs$ also
allow $x=y$. The two relations are converse and transitive. Indeed,
concatenating two paths of the same sign cannot introduce an immediate
reversal. One such step changes level by at most one. To see this,
append one block to the path from $o$ to $x$ and cancel retracings.
The resulting path has at most one additional block. Apply the same
argument with the opposite sign for the reverse inequality.

Let $\Lambda_x$ be the structure obtained by viewing $\Lambda$ from $x$. Across
one edge, $(\Pi,\star\Sigma)$ becomes $(\Sigma,\br\Pi)$.
All levels continue to be measured from $o$. Write $\Lambda+_x\Delta$
for insertion of a comma component $\Delta$ at $x$ in the original
tree.

\begin{lemma}[Structural substitution]\label{transfer}
Suppose a map from the positions of $\Delta$ into $\Lambda$ takes its root to
$x$, preserves local formula entries by inclusion and sends each
$\star$-edge to $R_\star^\Lambda$. If $\der\Delta\Rightarrow \alpha$, then
$\der \Lambda_x\Rightarrow \alpha$. In particular, we have the following admissible inference.
\begin{equation}\label{cutat}
 \frac{\der \Lambda_x\Rightarrow \alpha\qquad
       \der (\Lambda+_x \alpha)_y\Rightarrow \theta}
      {\der \Lambda_y\Rightarrow \theta}.
\end{equation}
\end{lemma}
\begin{proof}
For $uR_\star^\Lambda v$ a proof with antecedent $\star \Lambda_v$ may be
continued with antecedent $\Lambda_u$, also inside any fixed context.
For one edge this is precisely
\[
  \frac{\Gamma[\star(\br\Pi,\Sigma)]\Rightarrow \theta}
       {\Gamma[\Pi,\star\Sigma]\Rightarrow \theta}\ (\mathrm{Wk}_\star).
\]
For a path of length $l>1$ first apply $(4_\star)$ $l-1$ times.
Apply the one-edge inference from inside out. For an empty path use
$(\mathrm T_\star)$.

Now argue by induction on $\Delta$. At a position mapped to $u$,
enlarge each formula entry to $\Lambda_u$ by weakening, using $(\top)$ for
an empty product. For a component $\star\Pi$ first change $\Pi$ into
$\Lambda_v$ by induction and then use the preceding inference. For comma,
contract the two resulting copies of $\Lambda_u$. In particular different
components may use the same positions in $\Lambda$.

For~\eqref{cutat} cut the first derivation into the added occurrence
of $\alpha$ in the second. The inserted copy of $\Lambda_x$ maps to the original
positions in $\Lambda_y$, and all other positions map identically. The
first assertion now gives the conclusion.\qed
\end{proof}

\begin{definition}\label{read}
An antecedent expression is formed from entries in $E$ and a new
symbol $e$ by comma, the two structural operators and finite formal
alternatives, written $\Delta\alt \Pi$. Write $0$ for no alternatives and
$1$ for the empty comma product. For $\Lambda\in\mathcal K_d$ an expression
\emph{occurs at} $x$ according to the following clauses.
\begin{itemize}
\item A formula occurs if it is a local entry. The formula $\top$ and
$1$ occur everywhere. The symbol $e$ occurs only at the original root.
\item $(\Delta,\Pi)$ occurs if both components occur at $x$, and $\Delta\alt \Pi$
occurs if at least one does. The expression $0$ occurs nowhere.
\item $\star \Delta$ occurs if $\Delta$ occurs at some $y$ with $xR_\star^\Lambda y$.
\end{itemize}
For any formula $\theta$ we write
\begin{equation}\label{reading}
 \Delta\sat \theta\quad\text{iff}\quad
 \der \Lambda_x\Rightarrow \theta\ \text{whenever $\Delta$ occurs at $x$ in $\Lambda\in\mathcal K_d$}.
\end{equation}
\end{definition}

We call $\Delta\sat \theta$ an \emph{indexed sequent}. Its derivability always means the condition on ordinary derivations in~\eqref{reading}. In
particular, if $\Delta$ is an ordinary structure in $\mathcal K_d$, then
$\Delta\sat \theta$ iff $\der \Delta\Rightarrow \theta$, by the identity occurrence
and Lemma~\ref{transfer}. A formula $\alpha\vee\beta$ is one entry, whereas
$\alpha\alt\beta$ denotes two alternatives.

A context is built from the hole by comma with a fixed expression and
by the structural operators. An occurrence of $\Gamma[-]$ has a designated
position $x$ for the hole and a position $y$ for the whole expression.
It imposes the prescribed path requirements and the occurrences of
all fixed parts, leaving $x$ free. Thus $\Gamma[\Delta]$ occurs at $y$ iff some
such $x$ admits an occurrence of $\Delta$. In particular $x=y$ is allowed.
Comma and the structural operators distribute over alternatives. We
may therefore treat each expression and each context as a finite
family of structures or contexts without alternatives.

\subsection{Finite Interpolation}

\begin{lemma}\label{newint}
Let $\Phi$ be a structure with $n$ positions and no formal alternatives. There are
finitely many structures $\Omega_i$, possibly with entries $e$, such that
\begin{enumerate}
\item $\Phi$ and the family of the $\Omega_i$ have exactly the same occurrences
in every $\Lambda\in\mathcal K_d$, also in every context,
\item each $\Omega_i$ has at most $1+2dn$ positions and at most $2d$ blocks on
each branch,
\item writing $\Omega_i^-$ for $\Omega_i$ with each $e$ replaced by $\top$, for
every $\theta$ we have
\begin{equation}\label{interpol}
      \Phi\sat \theta\quad\Longleftrightarrow\quad
      \der\bigvee_i f(\Omega_i^-)\Rightarrow \theta .
\end{equation}
\end{enumerate}
Assertions (1) and (2) hold for a context with the position of the hole
counted among the $n$ positions.
\end{lemma}
\begin{proof}
Fix an occurrence of $\Phi$ at $y$ in $\Lambda$. Mark the image of every
position of $\Phi$, including $y$, and mark the original root $o$.
Take the union of the paths from $o$ to the chosen positions. Keep the
required formula entries at their images. Keep all marked positions,
all branch points, and every point at which the sign changes on a
downward path. Replace the intervening nonempty paths of constant
sign by single edges of that sign.

There are at most $n+1$ marked positions and at most $n-1$ branch
points, since each leaf is among the chosen positions. Before restoring
the changes of sign we have at most $2n$ positions. Each connecting
path contributes at most $d$ edges after shortening. Thus the reduced
tree $\Omega$, still rooted at $o$, has at most $1+2dn$ positions. It lies
in $\mathcal K_d$. Each required step still exists, since both its ends
were kept and a nonempty step remains nonempty. Coincident images
remain coincident.

View $\Omega$ from $y$ and insert $e$ at $o$. The result is one of the
$\Omega_i$. A path in this view first goes up and then down in the original
tree, hence has at most $2d$ blocks. There are only finitely many
results up to exchange and contraction, by the size bound and finiteness
of $E$. The given occurrence of $\Phi$ provides an occurrence of this
$\Omega_i$. Conversely, an occurrence of $\Omega_i$ preserves all the retained
steps in either direction, since opposite signs give converse
relations. The entry $e$ fixes the original root. Composing with the
chosen occurrence in $\Omega$ recovers $\Phi$.

For a context retain the position of the hole as well as the output,
and put the hole at its retained image. This preserves exactly the
same pairs of positions. No disjointness of the fixed parts and the
inserted structure is required.

Finally $\Phi\sat \theta$ gives $\der \Omega_i^-\Rightarrow \theta$ by taking $\Omega$
itself at $y$. Conversely, apply Lemma~\ref{transfer} to an occurrence
of a suitable $\Omega_i$. Antecedent translation and the disjunction rules
give~\eqref{interpol}, with $\bot$ for the empty family.\qed
\end{proof}

The interpolant in~\eqref{interpol} need not belong to $T^*$.
Moreover, its size depends on the number $n$ of positions of $\Phi$.
Only the bound $2d$ on the number of blocks is independent of $n$.
We now show how this bound suffices for choosing finitely many
representative derivations.

\begin{definition}\label{enlarge}
Write $\Delta\preceq \Delta'$ if $\Delta'$ is obtained from $\Delta$ by finitely many
applications of $(\mathrm{Wk})$, $(4_\circ)$ and $(4_\bullet)$,
allowing exchange, associativity and the empty comma product.
The rules may be used at any position. The entry $e$ is allowed.
For one-hole contexts, $\Gamma[-]\preceq \Gamma'[-]$ requires a single sequence
of such steps leaving the hole intact, valid for every filling.
\end{definition}

The relation is reflexive and transitive. If $\Delta\preceq \Delta'$, each
occurrence of $\Delta'$ gives an occurrence of $\Delta$ at the same position.
For weakening forget the added component. For $(4_\star)$ compose
the two steps by transitivity of $R_\star^\Lambda$. Thus $\Delta\sat \theta$ implies
$\Delta'\sat \theta$, also inside any fixed context.

The next lemma will be applied to the two parts of a sequent
$\Gamma[\Delta]\sat \theta$. We must be able to enlarge $\Delta$ while keeping $\Gamma[-]$
fixed, and to enlarge $\Gamma[-]$ while keeping $\Delta$ fixed.

\begin{lemma}[Enlargement of antecedents]\label{wq}
Fix a finite set of entries and a nonnegative integer $b$. Consider
structures without formal alternatives in which each branch has at
most $b$ blocks. In every infinite sequence $\Delta_0,\Delta_1,\ldots$ of such
structures there are $i<j$ with $\Delta_i\preceq \Delta_j$. The assertion holds
also for one-hole contexts. In every infinite sequence of pairs
$(\Delta_i,\Gamma_i[-])$ subject to the same bounds we can choose the
\emph{same} $i<j$ so that
\[
             \Delta_i\preceq \Delta_j\qquad\text{and}\qquad
             \Gamma_i[-]\preceq \Gamma_j[-].
\]
\end{lemma}
\begin{proof}
Consider the immediate
components of $\Delta$ in $\star \Delta$. A component beginning with a structural operator gives rise to one of two cases.
\begin{itemize}
\item If $\Delta=(\Xi,\star \Pi)$, deleting the outer $\star$ need
not decrease the number of blocks on the branch through $\Pi$.
But the inner component can be enlarged to the whole structure.
Indeed, with any fixed succedent $\theta$ we have
\begin{equation}\label{stretch}
 \frac{\displaystyle
       \frac{\star \Pi\Rightarrow \theta}
            {\star\star \Pi\Rightarrow \theta}\ (4_\star)}
      {\star(\Xi,\star \Pi)\Rightarrow \theta}\ (\mathrm{Wk}).
 \tag{*}
\end{equation}
Hence $\star \Pi\preceq\star \Delta$. For empty $\Xi$ the first
inference suffices.
\item If $\Delta=(\Xi,\br \Pi)$, each branch through $\br \Pi$ begins
in $\star \Delta$ with two opposite signs. Removing the first sign
removes one whole block. The component $\br \Pi$ therefore has
at most $b-1$ blocks on each branch.
\end{itemize}

For example, in $\circ(t,\circ(q\vee r,\bullet s))$ the inner
$\circ(q\vee r,\bullet s)$ still has two blocks. Inference~\eqref{stretch}
recovers the displayed structure from it. In
$\circ(q\vee r,\bullet s)$ the component $\bullet s$ has only one
block. These two observations will be used separately in the
induction on $b$.

Steps~1 and~2 below deal with the unbounded number of immediate
components. Step~3 deals with their unbounded depth. We prove the
required case of Higman's lemma~\cite{higman} and adapt the minimal
bad sequence argument of Nash-Williams~\cite{nash} for Kruskal's
tree theorem~\cite{kruskal} to inference~\eqref{stretch}.

\emph{1. Choosing common indices.}
For a reflexive and transitive comparison, call a sequence \emph{bad}
if no earlier term is below a later one. Suppose a class has no
infinite bad sequence. Every infinite sequence in the class has an
infinite nondecreasing subsequence. To see this, some term must be
below infinitely many later terms. Otherwise, select the first term
and delete it and the finitely many later terms above it. Repeat with
the remaining infinite sequence. No selected term is below a later
selected term, a contradiction. Now choose a term below infinitely
many later terms, retain only those later terms, and repeat on the
retained sequence. This gives the required subsequence.

Consequently, for pairs we can first pass to an infinite nondecreasing
subsequence in the first coordinate and then do the same for the
second coordinate within that subsequence. Both comparisons now
hold at the same indices. This works for any fixed finite number
of coordinates.

\emph{2. Comparing lists of immediate components.}
Suppose that the possible components admit no infinite bad sequence.
Compare two finite lists by matching each entry of the first with a
greater or equal entry of the second, in order and at distinct
positions. Unmatched entries of the second list are allowed. When
the entries are comma components, each matched component can be
enlarged in place and unmatched components can be added by weakening.
By exchange we may list the components in any chosen order.

We prove that the lists admit no infinite bad sequence. Suppose
otherwise. Choose $W_0$ of least length among lists starting an
infinite bad sequence. After $W_0,\ldots,W_{n-1}$ have been chosen,
choose a shortest $W_n$ for which this prefix followed by $W_n$
still admits an infinite bad continuation. Every finite prefix so
obtained is bad, hence the whole sequence is bad.

No $W_i$ is empty, since the empty list fits into every list. Write
$W_i=\Psi_i a_i$ by removing the last entry $a_i$. By Step~1 choose
$i_0<i_1<\cdots$ with nondecreasing last entries. Consider
\[
              W_0,\ldots,W_{i_0-1},\quad \Psi_{i_0},\Psi_{i_1},\ldots .
\]
A comparison within the unchanged prefix is impossible. If an old
$W_h$ fits into $\Psi_{i_j}$, it fits into $W_{i_j}$. If $\Psi_{i_j}$ fits
into $\Psi_{i_l}$ for $j<l$, append the match of $a_{i_j}$ with
$a_{i_l}$. This gives a match of $W_{i_j}$ with $W_{i_l}$.
All three possibilities contradict the original choice. Thus the
new sequence is bad. Its prefix before $i_0$ is unchanged and its
term at $i_0$ is shorter, contradicting minimality.

\emph{3. Induction on the number of blocks.}
We prove the assertion for structures. At $b=0$ there are only
local entries. By our convention they form a subset of a finite set,
so two terms agree. Suppose $b>0$ and the result holds for $b-1$.

Fix a sign $\star$. We first treat structures of the form $\star \Delta$
with at most $b$ blocks on each branch, counting the initial $\star$.
If an infinite bad sequence of these exists, choose one
\[
                       \star \Delta_0,\ \star \Delta_1,\ \star \Delta_2,\ldots
\]
as in Step~2, now minimizing the number of positions at every
successive choice. For each $i$ write
\[
 \Delta_i=(\Xi_i,\
       \star \Phi_{i1},\ldots,\star \Phi_{im_i},\
       \br \Psi_{i1},\ldots,\br \Psi_{in_i}),
\]
where $\Xi_i$ lists the local entries and either list of
components may be empty. Their lengths $m_i,n_i$ need not be bounded.

\emph{The opposite sign.}
All components $\br \Psi_{ij}$ have at most $b-1$ blocks. In
particular, if $b=1$ this list is empty. The induction hypothesis
applies to the components. By Step~2 their
finite lists admit no infinite bad sequence.

\emph{The same sign.}
Consider all the components $\star \Phi_{ij}$ occurring in the chosen
sequence. Each has fewer positions than $\star \Delta_i$, and by
\eqref{stretch} each satisfies
\[
                       \star \Phi_{ij}\preceq\star \Delta_i .
\]
We claim that these components admit no infinite bad sequence.
Suppose they do. Passing to a subsequence, write its terms as
$\Theta_0,\Theta_1,\ldots$, where $\Theta_j$ comes from $\star \Delta_{i_j}$ and
$i_0<i_1<\cdots$. This extraction is possible because any finite
initial segment of the original sequence supplies only finitely many
components, and a bad sequence cannot repeat any one of them.

Replace the original tail beginning at $i_0$ by this sequence of
components. We obtain
\[
            \star \Delta_0,\ldots,\star \Delta_{i_0-1},\quad \Theta_0,\Theta_1,\ldots .
\]
The prefix and the new tail are each bad. A comparison across them
would give
\[
             \star \Delta_h\preceq \Theta_j\preceq\star \Delta_{i_j}
                  \qquad(h<i_0\le i_j),
\]
contradicting badness of the original sequence. Thus the displayed
sequence is bad. Each $\Theta_j$ still starts with $\star$ and satisfies
the block bound $b$. In particular $\Theta_0$ was an admissible choice
at $i_0$, with strictly fewer positions than $\star \Delta_{i_0}$. This
contradicts minimality and proves the claim. Step~2 now applies to
the lists of same-sign components as well.

\emph{Reassembling the antecedent.}
Pass to an infinite subsequence on which $\Xi_i$ is constant.
Use Steps~1 and~2 to choose $i<j$ for which both lists of $\Delta_i$
match the corresponding lists of $\Delta_j$. Enlarge the matched
components under the outer $\star$ and weaken in all unmatched
components. This gives $\star \Delta_i\preceq\star \Delta_j$, a contradiction.
The argument works for either value of $\star$.

An arbitrary antecedent has local entries, a list of $\circ$-components
and a list of $\bullet$-components. We have just proved the assertion
for the individual components of each list at bound $b$. Applying
Steps~1 and~2 once more gives two comparable antecedents. This
completes the induction.

\emph{4. Contexts and pairs.}
Fill the hole with a fresh entry $h$ occurring exactly once and
keep the mark throughout the comparison. Weakening
and $(4_\star)$ preserve this occurrence. The final structure
also has exactly one $h$. No step can therefore have added a new
$h$ at a different position. A redundant copy at the same position
may simply be omitted.
Replacing $h$ throughout by any filling therefore gives one and the
same sequence of context enlargements. Apply Step~1 to the structures
and the contexts to obtain the last assertion.\qed
\end{proof}

To illustrate the last assertion, take the two parts of
Fig.~\ref{branches} separately. For $m,n\ge1$ put
\[
  \Delta_m=(q\vee r,\bullet^m s),\qquad
  \Gamma_n[-]=(p,\circ^n[-],\bullet t).
\]
Each $\Delta_m$ and each $\Gamma_n[-]$ has at most one block on any branch.
Consider the three pairs in the order
\[
       (\Delta_1,\Gamma_2[-]),\qquad (\Delta_2,\Gamma_1[-]),\qquad (\Delta_2,\Gamma_2[-]).
\]
The first two satisfy $\Delta_1\preceq \Delta_2$, but $\Gamma_2[-]\npreceq \Gamma_1[-]$.
The path to the hole cannot be shortened by any of the permitted
rules. Thus the first pair does not cover the second. The first
and third pairs work together, since $(4_\bullet)$ enlarges $\Delta_1$
to $\Delta_2$ and $\Gamma_2[-]$ stays fixed. The second and third also work,
now by $(4_\circ)$ in the context with $\Delta_2$ fixed.

\subsection{Finite Replacement in Arbitrary Contexts}
The bound on blocks in Lemma~\ref{wq} is essential for this comparison.
For instance the unique path to $p$ in $(\circ\bullet)^n p$ has
$2n$ blocks. Enlarging this structure does not alter the number of
blocks on the path to the original occurrence of $p$. Hence distinct
members of this sequence cannot be obtained from one another by
the prescribed enlargements.

Following the use of contexts in~\cite[Definition~14]{ywl}, we
distinguish a substructure from its surroundings. Here the judgement
also retains the bound $d$ of Definition~\ref{read}.

We call $\Gamma[\Delta]\sat \theta$ a \emph{marked sequent} when the displayed
occurrence of $\Delta$ is distinguished. The mark records the decomposition
into $\Delta$ and $\Gamma[-]$.
\begin{lemma}[Finite representatives]\label{rep}
There is a finite list of derivable marked sequents
\[
             \Gamma_1[\Delta_1]\sat \theta_1,\ldots,\Gamma_m[\Delta_m]\sat \theta_m
\]
with $\theta_i\in E$ and with $\Delta_i,\Gamma_i[-]$ individually of block bound
$2d$, having the following property. For any derivable marked sequent
$\Gamma[\Delta]\sat \theta$ subject to the same restrictions, some $i$ satisfies
\begin{equation}\label{cover}
       \theta_i=\theta,\qquad \Delta_i\preceq \Delta,\qquad \Gamma_i[-]\preceq \Gamma[-].
\end{equation}
Here each part is taken without alternatives. The entire list can
be witnessed by finitely many ordinary derivations.
\end{lemma}
\begin{proof}
Fix $\theta\in E$. Say that $(\Delta_i,\Gamma_i[-])$ covers $(\Delta,\Gamma[-])$ if the
two comparisons in~\eqref{cover} hold. An enlargement in the context
can be made with $\Delta_i$ in the hole. The enlargement inside the hole
can then be made in the new context. Thus
\[
  \Gamma_i[\Delta_i]\sat \theta\quad\Longrightarrow\quad \Gamma[\Delta_i]\sat \theta
                        \quad\Longrightarrow\quad \Gamma[\Delta]\sat \theta .
\]
This explains why the two comparisons must use a common index.

If there is no derivable instance, take the empty list. Otherwise
choose one derivable instance. Whenever the chosen list fails to
cover all derivable instances, choose an uncovered one and append it.
If the process could continue indefinitely, then for every $i<j$
we would have
\[
           \Delta_i\npreceq \Delta_j\quad\text{or}\quad
                    \Gamma_i[-]\npreceq \Gamma_j[-].
\]
This contradicts the assertion about pairs in Lemma~\ref{wq}
with $b=2d$. Hence a finite list suffices. Take the union of these
lists over the finitely many $\theta\in E$.

Finally, each chosen sequent $\Gamma_i[\Delta_i]\sat \theta_i$ still quantifies
over all occurrences. Apply Lemma~\ref{newint} to the filled
structure $\Gamma_i[\Delta_i]$. It yields finitely many ordinary sequents
$\Omega_j^-\Rightarrow \theta_i$, all derivable by~\eqref{reading}.
Choose one derivation of each. By~\eqref{interpol} these derivations
suffice for that representative. There are finitely many
representatives, so the total number of derivations is finite.\qed
\end{proof}

For instance, let $\theta=\lozenge q\vee\lozenge r$. From the two
identity sequents for $q,r$ we get $\circ q\Rightarrow \theta$ and
$\circ r\Rightarrow \theta$ by diamond right followed by disjunction
right. Hence
\[
   \frac{\circ q\Rightarrow \theta\qquad\circ r\Rightarrow \theta}
        {\circ(q\vee r)\Rightarrow \theta}\ (\vee L).
\]
Designate $q\vee r$ in the conclusion. Weakening inside the hole
adds $\bullet s$, and weakening outside adds $p,\bullet t$. This
gives the left side of Fig.~\ref{branches}. With the notation above,
the passage to the right side is
\[
 \frac{\displaystyle
       \frac{\Gamma_1[\Delta_1]\Rightarrow \theta}{\Gamma_2[\Delta_1]\Rightarrow \theta}\ (4_\circ)}
      {\Gamma_2[\Delta_2]\Rightarrow \theta}\ (4_\bullet).
\]
More generally, $n-1$ applications of $(4_\circ)$ and $m-1$ of
$(4_\bullet)$ give $\Gamma_n[\Delta_m]\Rightarrow \theta$. Thus one derivation
suffices for this entire family. Lemma~\ref{rep} gives a finite
family of representative derivations for the general case.

\begin{definition}\label{neworder}
For antecedent expressions put
\begin{equation}\label{cxt}
 \Phi\le_d \Psi\quad\text{iff}\quad
  \Gamma[\Psi]\sat \theta\ \Longrightarrow\ \Gamma[\Phi]\sat \theta
  \quad\text{for all }\Gamma[-]\text{ and }\theta\in E .
\end{equation}
Write $\Phi\sim_d \Psi$ for mutual comparison, $\classd \Phi$ for the equivalence
class of $\Phi$, and $\quot_d$ for the ordered set of these classes.
The subscript distinguishes this quotient from that of
Definition~\ref{defQ}. We
suppress its dependence on $E$ and $\G$.
\end{definition}

\begin{lemma}[Contextual replacement]\label{pair}
For any single structure $\Delta$ of block bound $2d$ put
\[
 I(\Delta)=\{i:\Delta_i\preceq \Delta\}=\{i_1,\ldots,i_l\},\qquad \Delta'=(\Delta_{i_1},\ldots,\Delta_{i_l}),
\]
where the latter expression denotes the comma product, taken to be
$1$ for the empty index set. Then $\Delta'\sim_d \Delta$. In particular $\quot_d$
is finite.
\end{lemma}
\begin{proof}
First take $\Gamma[-]$ without alternatives and of block bound $2d$.
If $\Gamma[\Delta]\sat \theta$, take $i$ from~\eqref{cover}. Then $i\in I(\Delta)$, so
we can reason as follows.
\[
 \frac{\displaystyle
    \frac{\Gamma_i[\Delta_i]\sat \theta}{\Gamma[\Delta_i]\sat \theta}
         \ \text{(enlarge the context)}}
      {\Gamma[\Delta']\sat \theta}\ \text{(weaken inside the hole)}.
\]
In particular, this direction starts with a chosen representative.
It requires no deletion of assumptions from a derivation of
$\Gamma[\Delta]\sat \theta$.

Conversely, given $\Gamma[\Delta']\sat \theta$, enlarge each $\Delta_i$ occurring in
$\Delta'$ to $\Delta$. The comma product of identical copies of $\Delta$ has the
same occurrences as $\Delta$, since positions may be shared. If $I(\Delta)$ is
empty, use weakening. For an arbitrary $\Gamma[-]$, first distribute formal
alternatives and apply the open version of Lemma~\ref{newint} to each
context. The hole and output positions are preserved simultaneously,
so both implications apply to every resulting context.

Finally Lemma~\ref{newint} expresses every $\Phi$ as a finite family
of such $\Delta$ in all contexts. Replace each by $\Delta'$. There are at most
$2^m$ comma products and thus at most $2^{2^m}$ families of alternatives.
Moreover, if $|\Delta_i|$ counts positions, each product has at most
\begin{equation}\label{height}
                       N=1+\sum_{i=1}^m|\Delta_i|
\end{equation}
positions, since the outer positions are shared. Its height and the
number of children at any position are at most $N-1$.\qed
\end{proof}

The bound in~\eqref{height} applies to the replacements. It is
obtained after choosing finitely many representatives. The proof
does not bound the heights of the input structures or prescribe a
depth at which to stop searching for cut-free proofs.

\section{Finite Algebras for the Full Language}\label{quotient}
\subsection{The Quotient Algebra}

In the construction of Sect.~\ref{free} finite disjunctions give joins,
and implication and the two boxes are defined as greatest solutions
of inequalities. We retain these definitions. The possibility of
taking the class of $\star \Delta$ directly is supplied by
Lemma~\ref{pair}.

\begin{definition}
On $\quot_d$ put
\begin{equation}\label{ops}
\begin{aligned}
 \classd\Delta\wedge\classd\Pi&=\classd{(\Delta,\Pi)},&
 \classd\Delta\vee\classd\Pi&=\classd{\Delta\alt\Pi},\\
 \lozenge\classd\Delta&=\classd{\circ\Delta},&
 \blacklozenge\classd\Delta&=\classd{\bullet\Delta},\\
 0&=\classd 0,&1&=\classd 1,\\
 \square b&=\bigvee\{u:\blacklozenge u\le b\},&
 \blacksquare b&=\bigvee\{u:\lozenge u\le b\},\\
 a\to b&=\bigvee\{u:u\wedge a\le b\}.&&
\end{aligned}
\end{equation}
Here the meet is induced by comma. We reserve $\wedge^*$ for
the distributed meet of Definition~\ref{defQ}.
\end{definition}

\begin{lemma}\label{qalg}
The algebra defined by~\eqref{ops} is a finite algebra for the logic
under consideration.
\end{lemma}
\begin{proof}
Composition of contexts in~\eqref{cxt} gives monotonicity for comma
and both signs. If every occurrence of $\Delta$ is one of $\Pi$, then
$\classd{\Delta}\le\classd{\Pi}$, since occurrences are preserved by contexts. Thus comma
gives a lower bound. If $\classd{\Sigma}\le\classd{\Delta},\classd{\Pi}$, monotonicity gives
$\classd{\Sigma}=\classd{(\Sigma,\Sigma)}\le\classd{(\Delta,\Pi)}$. Moreover,
\[
 \Gamma[\Delta\alt \Pi]\sat \theta\quad\text{iff}\quad
 \Gamma[\Delta]\sat \theta\text{ and }\Gamma[\Pi]\sat \theta.
\]
This gives the least upper bound and its independence of the
representatives. The bounds, distributivity, additivity of the two
diamonds and preservation of zero follow from the occurrence clauses.
As in Lemma~\ref{laws}, finiteness makes the indicated joins solutions
of the respective inequalities.

If $\Delta$ occurs at $x$ and $\Pi$ at $y$ with $xR_\star^\Lambda y$, then
$\br \Delta$ occurs at $y$ via $x$. Hence $(\Delta,\star \Pi)$ entails
$\star(\br \Delta,\Pi)$ by inclusion of occurrences, proving~\eqref{inter}.
Transitivity gives~\eqref{four}. In the reflexive case the empty step
gives~\eqref{reflex}.\qed
\end{proof}

For $\alpha\in E$ write $\classd \alpha$ for the class of the expression
consisting of the single entry $\alpha$. The following lemma relates the
order defined by \emph{all} contexts to an ordinary succedent.

\begin{lemma}\label{compare}
For $\alpha\in E$ and any $\Delta$,
\begin{equation}\label{single}
                  \classd{\Delta}\le\classd \alpha\quad\text{iff}\quad \Delta\sat \alpha.
\end{equation}
In particular, $\classd \alpha\le\classd \beta$ iff
$\der \alpha\Rightarrow \beta$ for $\alpha,\beta\in E$.
\end{lemma}
\begin{proof}
For the forward implication take the empty context and use $\alpha\sat \alpha$.
Conversely, suppose $\Delta\sat \alpha$ and $\Gamma[\alpha]\sat \theta$. Take an occurrence
of $\Gamma[\Delta]$ at $y$ in $\Lambda$, with the hole at $x$. We have
$\der \Lambda_x\Rightarrow \alpha$. Add $\alpha$ at $x$. All old occurrences
persist and now $\Gamma[\alpha]$ occurs at $y$. Thus
$\der(\Lambda+_x \alpha)_y\Rightarrow \theta$. Apply~\eqref{cutat}. For the last
assertion take the one-position structure $\alpha$ and use
Lemma~\ref{transfer} for the converse.\qed
\end{proof}

\subsection{Preservation of Formulae}
There are two interpretations of a formula $\alpha\in E$ in $\quot_d$.
One is its class $\classd \alpha$ as a single entry. The other is the
value obtained by applying the operations of~\eqref{ops} to the
values of its variables. We first compare the propositional operations.

\begin{lemma}\label{prop}
Whenever the displayed formulae belong to $E$ we have
\begin{equation}\label{propid}
\begin{aligned}
 \classd\bot&=0,& \classd\top&=1,\\
 \classd{\alpha\wedge \beta}&=\classd \alpha\wedge\classd \beta,&
 \classd{\alpha\vee \beta}&=\classd \alpha\vee\classd \beta,\\
 \classd{\alpha\to \beta}&=\classd \alpha\to\classd \beta.&&
\end{aligned}
\end{equation}
\end{lemma}
\begin{proof}
An occurrence of $\bot$ anywhere in the antecedent suffices to prove
any goal by $(\bot)$, and $\top$ occurs everywhere. The meet equality
follows by the projections, conjunction right and~\eqref{single}.

The two injections give $\classd \alpha\vee\classd \beta\le\classd{\alpha\vee \beta}$.
For the converse, assume $\Gamma[\alpha]\sat \theta$ and $\Gamma[\beta]\sat \theta$.
An occurrence of $\Gamma[\alpha\vee \beta]$ at $y$ has the single entry $\alpha\vee \beta$
at the hole position $x$. Add $\alpha$ there in one copy and $\beta$ there in
another. The two assumptions give the premises of
\[
 \frac{\displaystyle
   \frac{(\Lambda+_x \alpha)_y\Rightarrow \theta\qquad(\Lambda+_x \beta)_y\Rightarrow \theta}
        {(\Lambda+_x(\alpha\vee \beta))_y\Rightarrow \theta}\ (\vee L)}
      {\Lambda_y\Rightarrow \theta}\ (\mathrm{Conf}).
\]
Both occurrences of the context are retained. In particular, the
argument does not infer that a single entry $\alpha\vee \beta$ contains an
entry $\alpha$ or an entry $\beta$.

Implication left gives
$\classd{\alpha\to \beta}\wedge\classd \alpha\le\classd \beta$ by~\eqref{single}.
If $\classd{\Delta}\wedge\classd \alpha\le\classd \beta$, add $\alpha$ at any occurrence
of $\Delta$ at $x$. By~\eqref{single} this gives
$\Lambda_x,\alpha\Rightarrow \beta$. Implication right and~\eqref{single} yield
$\classd{\Delta}\le\classd{\alpha\to \beta}$, as required.\qed
\end{proof}

Let $E_0=e$ and $E_{i+1}=E_i\alt\circ E_i\alt\bullet E_i$.
Put $e_i=\classd{E_i}$. The expression $E_i$ occurs precisely at positions
of level at most $i$. Indeed one step changes level by at most one,
and the entire final block on the path from the original root can
be retraced in one step. Hence $e_d=1$.

\begin{lemma}\label{modal}
Suppose $d>0$ and put $g=e_{d-1}$. Whenever the indicated formulae
belong to $E$, we have
\begin{equation}\label{modalid}
\begin{aligned}
 \lozenge\classd\alpha &\le\classd{\lozenge\alpha},&
 g\wedge\classd{\lozenge\alpha}&\le\lozenge\classd\alpha,\\
 \blacklozenge\classd\alpha &\le\classd{\blacklozenge\alpha},&
 g\wedge\classd{\blacklozenge\alpha}&\le\blacklozenge\classd\alpha,\\
 \blacklozenge\classd{\square\alpha}&\le\classd\alpha,&
 g\wedge\square\classd\alpha&\le\classd{\square\alpha},\\
 \lozenge\classd{\blacksquare\alpha}&\le\classd\alpha,&
 g\wedge\blacksquare\classd\alpha&\le\classd{\blacksquare\alpha}.
\end{aligned}
\end{equation}
\end{lemma}
\begin{proof}
For the first column apply Lemma~\ref{transfer} and~\eqref{single} to
\[
 \circ\alpha\Rightarrow\lozenge\alpha,\quad
 \bullet\alpha\Rightarrow\blacklozenge\alpha,\quad
 \bullet\square\alpha\Rightarrow\alpha,\quad
 \circ\blacksquare\alpha\Rightarrow\alpha .
\]
For the second column assume $\Gamma[\circ\alpha]\sat\theta$.
Suppose that $\Gamma[(E_{d-1},\lozenge\alpha)]$ occurs at $y$ in
$\Lambda\in\mathcal K_d$ with the hole at $x$. Add a fresh component
$\circ\alpha$ at $x$. Since the level of $x$ is at most $d-1$, the
new structure still belongs to $\mathcal K_d$. The assumed indexed
sequent therefore gives
\[
                 \der(\Lambda+_x\circ\alpha)_y\Rightarrow\theta .
\]
The fresh edge is still outgoing at $x$ when viewed from $y$. Apply $(\lozenge L)$
and contract the duplicate $\lozenge\alpha$.

For $\square$ take $\classd\Delta=\square\classd\alpha$.
At an occurrence of $(E_{d-1},\Delta)$ at $x$, attach a fresh
$\circ$-child $z$ with no local entries. Then $\bullet\Delta$
occurs at $z$ via $x$. By adjunction
$\blacklozenge\classd\Delta\le\classd\alpha$, so~\eqref{single}
gives $\der\bullet\Lambda_x\Rightarrow\alpha$ when the new structure
is viewed from $z$. Apply $(\square R)$ and~\eqref{single} again.
For $\blacklozenge,\blacksquare$ use a fresh $\bullet$-child and
apply $(\blacklozenge L)$ and $(\blacksquare R)$, respectively.\qed
\end{proof}

\begin{lemma}[Subformula lemma]\label{local}
Let $\sigma(p)=\classd p$ for $p\in E$ and $\sigma(p)=0$ for the
other variables. For every $\alpha\in E$ and $i+\md(\alpha)\le d$ we have
\begin{equation}\label{loc}
                e_i\wedge\sigma(\alpha)=e_i\wedge\classd \alpha .
\end{equation}
\end{lemma}
\begin{proof}
Induct on $\alpha$. The atomic case is immediate. For constants,
conjunction and disjunction use Lemma~\ref{prop} and distributivity.
For implication observe that whenever $v\le e_i$,
\[
 v\le a\to b\quad\text{iff}\quad
 v\wedge(e_i\wedge a)\le e_i\wedge b .
\]
Thus the two local equalities for the arguments determine the lower
bounds of the two implications below $e_i$. Apply~\eqref{propid}.

For a modal step $i<d$. Since one step changes level by at most one,
the occurrence clauses give, for every $u\in \quot_d$,
\begin{equation}\label{shift}
\begin{aligned}
 e_i\wedge\lozenge u&=e_i\wedge\lozenge(e_{i+1}\wedge u),&
 \blacklozenge(e_i\wedge u)&\le e_{i+1},\\
 e_i\wedge\blacklozenge u&=e_i\wedge\blacklozenge(e_{i+1}\wedge u),&
 \lozenge(e_i\wedge u)&\le e_{i+1}.
\end{aligned}
\end{equation}
For $\lozenge\alpha$ apply the first equality to $\sigma(\alpha)$,
use the induction hypothesis at $i+1$ and apply the equality in
reverse to $\classd\alpha$. This gives $e_i\wedge\lozenge\classd\alpha$.
By~\eqref{modalid} and $e_i\le g$ this is
$e_i\wedge\classd{\lozenge\alpha}$.

For $\square\alpha$ take $v\le e_i$. By~\eqref{shift},
\[
 v\le\square u\quad\text{iff}\quad
 \blacklozenge v\le e_{i+1}\wedge u.
\]
Substitute $\sigma(\alpha)$ and then $\classd\alpha$ for $u$.
The right sides agree by induction. Hence
$e_i\wedge\square\sigma(\alpha)=e_i\wedge\square\classd\alpha$.
Apply~\eqref{modalid}, using the adjunction between
$\blacklozenge$ and $\square$. The second row of~\eqref{shift}
gives the two remaining cases by interchanging the colours.\qed
\end{proof}

\subsection{The Finite Model Property and Decidability}

\begin{theorem}[Algebraic finite model property]\label{main}
Both $\vfour$ and $\vsfour$ have the finite model property. More
precisely, let $F$ be a finite subformula-closed set containing the
constants, $d=\max\{\md(\alpha):\alpha\in F\}$, and $T,T^*$ as in
Sect.~\ref{free}. There are a finite algebra and an assignment
$\sigma$ such that for all $\alpha,\beta\in T^*$,
\begin{equation}\label{exactorder}
      \der \alpha\Rightarrow \beta\quad\text{iff}\quad
                    \sigma(\alpha)\le\sigma(\beta).
\end{equation}
\end{theorem}
\begin{proof}
Put $J=F\cup E(T^*)$ and $E=\bigcup_{\gamma\in J}\Sub(\gamma)$.
By Lemma~\ref{finiteT} both sets are finite. Forming $T$ and $T^*$
adds no tense operators, so the same $d$ suffices for $E$.

Use $\quot_d$ and the assignment of Lemma~\ref{local}. Soundness
gives the forward implication. Conversely, for $\alpha,\beta\in E$
with $\sigma(\alpha)\le\sigma(\beta)$ that lemma gives
\[
 e_0\wedge\classd \alpha=e_0\wedge\sigma(\alpha)
      \le e_0\wedge\sigma(\beta)=e_0\wedge\classd \beta\le\classd \beta .
\]
By~\eqref{single}, $(e,\alpha)\sat\beta$. Apply this to the one-position
tree with entry $\alpha$ to obtain $\der\alpha\Rightarrow\beta$.
Every member of $T^*$ is interderivable with a member of $J$ and
has the same value by soundness. Cut thus extends~\eqref{exactorder}
to all of $T^*$.

For an underivable $\Gamma\Rightarrow\alpha$ take $F$ to contain the
subformulae of $f(\Gamma)$ and $\alpha$. Antecedent translation and
\eqref{exactorder} give $\sigma(f(\Gamma))\nleq\sigma(\alpha)$.
For this single sequent the argument already works with $E=F$.\qed
\end{proof}

Thus $\cls\alpha\mapsto\sigma(\alpha)$ embeds the bounded distributive
lattice $|T^*|$ into $\quot_d$. Example~\ref{fork} explains the need
for additional elements to interpret the tense operators.

\begin{corollary}[Decidability]\label{decision}
Derivability in $\calcf$ and $\calcs$ is decidable.
\end{corollary}
\begin{proof}
Enumerate derivations and finite counteralgebras in parallel. On each
finite bounded distributive lattice take all pairs of zero- and
join-preserving maps. Compute implication and the boxes by~\eqref{ops},
check~\eqref{inter}, \eqref{four} and, for $\calcs$, \eqref{reflex},
and test all assignments to the input variables. By Theorems~\ref{complete}
and~\ref{main} exactly one search succeeds.\qed
\end{proof}

\clearpage
\section{Conclusion}\label{conclusion}

We have proved the finite model property for $\vfour$ and $\vsfour$
in the full language. In both cases we use interpolation in the
cut-free calculus to construct a finite tense algebra in which a
given underivable sequent fails.

For the disjunction-free fragments, each $\star\alpha$ with
$\alpha\in T^*$ can be represented by a formula in $T^*$. The quotient
of~\cite{liang} already satisfies the additional tense axioms
(Theorem~\ref{exact}). Example~\ref{fork} shows what changes in the
presence of disjunction. Two antecedents with the same consequences
in $T^*$ may cease to agree when a single formula is added to both.
We therefore require replacement to preserve derivability in every
antecedent context.

Transitivity plays a double role. As Simpson observed in his
calculus~\cite[p.~146]{simpson}, transitivity allows a formula of
fixed modal depth to be carried arbitrarily far down a branch.
In our calculus the rule $(4_\star)$ also allows one derivation to
serve for arbitrarily long blocks of the same sign. From a
derivation of $\Gamma[\circ\Delta]\Rightarrow\theta$ we obtain one
of $\Gamma[\circ^n\Delta]\Rightarrow\theta$ for every $n\ge1$.
Thus we can allow unbounded block lengths while inducting on the
number of blocks.

By finite interpolation (Lemma~\ref{newint}) it suffices to consider
pairs $(\Delta,\Gamma[-])$ in which each part has at most $2d$ blocks
on any branch. If we could keep choosing derivable marked sequents
with the same succedent $\theta\in E$ outside the reach of all earlier
choices, their pairs would contradict Lemma~\ref{wq}. Thus a finite
list suffices (Lemma~\ref{rep}). For each such sequent
$\Gamma[\Delta]\sat\theta$ a \emph{single} index $i$ satisfies
\[
  \theta_i=\theta,\qquad
  \Delta_i\preceq\Delta,\qquad \Gamma_i[-]\preceq\Gamma[-].
\]
We can therefore enlarge the context and the designated substructure
independently in the same derivation. This is the step that makes
replacement possible in arbitrary contexts and yields the finite
quotient $\quot_d$. The subformula lemma then relates the operations
of $\quot_d$ to the original formulae.

For each finite subformula-closed set $F$ containing the constants,
one finite algebra and one assignment preserve and reflect
derivability for \emph{all} pairs of formulae in $T^*$
(Theorem~\ref{main}). In particular, the input may contain disjunctions
within the scope of implications and of either box. Enumerating
derivations and finite counteralgebras in parallel therefore decides
derivability in the full language (Corollary~\ref{decision}). This
answers the question of Yu, Wang and Lin~\cite[p.~94]{ywl} for
$\vsfour$ and establishes the same result for $\vfour$ without
assuming reflexivity.

The proof leaves a quantitative question. How many representatives
are needed in Lemma~\ref{rep} as a function of the input size? A bound
on this number would give a bound on the size of the finite algebra
by Lemma~\ref{pair}.

\clearpage
\pdfbookmark[1]{References}{references}

\bibliographystyle{splncs04}
\bibliography{IKt4IKtS4}

@article{ewald,
  author = {Ewald, William Bragg},
  title = {Intuitionistic tense and modal logic},
  journal = {J. Symb. Log.}, volume = {51}, number = {1},
  pages = {166--179}, year = {1986}, doi = {10.2307/2273953}
}

@article{figallo,
  author = {Figallo, Aldo V. and Pelaitay, Gustavo},
  title = {An algebraic axiomatization of the {Ewald}'s intuitionistic tense logic},
  journal = {Soft Comput.}, volume = {18}, number = {10},
  pages = {1873--1883}, year = {2014}, doi = {10.1007/s00500-014-1317-6}
}

@inproceedings{liang,
  author = {Liang, Fei and Lin, Zhe},
  title = {On the decidability of intuitionistic tense logic without disjunction},
  booktitle = {Proceedings of the Twenty-Ninth International Joint Conference on Artificial Intelligence ({IJCAI} 2020)},
  editor = {Bessiere, Christian}, pages = {1798--1804},
  publisher = {International Joint Conferences on Artificial Intelligence Organization},
  year = {2020}, doi = {10.24963/ijcai.2020/249}
}

@article{nw,
  author = {Nemitz, William Charles and Whaley, Thomas Paul},
  title = {Varieties of implicative semi-lattices. {II}},
  journal = {Pacific J. Math.}, volume = {45}, number = {1},
  pages = {303--311}, year = {1973}, doi = {10.2140/pjm.1973.45.303}
}

@article{higman,
  author = {Higman, Graham},
  title = {Ordering by divisibility in abstract algebras},
  journal = {Proc. Lond. Math. Soc. (3)}, volume = {2}, number = {1},
  pages = {326--336}, year = {1952}, doi = {10.1112/plms/s3-2.1.326}
}

@article{kruskal,
  author = {Kruskal, Joseph B.},
  title = {Well-quasi-ordering, the tree theorem, and {Vazsonyi}'s conjecture},
  journal = {Trans. Amer. Math. Soc.}, volume = {95}, number = {2},
  pages = {210--225}, year = {1960}, doi = {10.1090/S0002-9947-1960-0111704-1}
}

@article{nash,
  author = {Nash-Williams, C. St. J. A.},
  title = {On well-quasi-ordering finite trees},
  journal = {Proc. Cambridge Philos. Soc.}, volume = {59}, number = {4},
  pages = {833--835}, year = {1963}, doi = {10.1017/S0305004100003844}
}

@article{cgt,
  author = {Ciabattoni, Agata and Galatos, Nikolaos and Terui, Kazushige},
  title = {Algebraic proof theory for substructural logics: Cut-elimination and completions},
  journal = {Ann. Pure Appl. Logic}, volume = {163}, number = {3}, 
  pages = {266--290}, year = {2012}, doi = {10.1016/j.apal.2011.09.003}
}

@misc{lyon,
  author = {Lyon, Tim S.},
  title = {Loop-checking and counter-model extraction for intuitionistic tense logics via nested sequents},
  howpublished = {arXiv:2603.29424v1 [cs.LO]}, year = {2026},
  url = {https://arxiv.org/abs/2603.29424v1}
}

@misc{girlando,
  author = {Girlando, Marianna and Kuznets, Roman and Marin, Sonia and Stra{\ss}burger, Lutz},
  title = {A decision procedure for intuitionistic modal logic {IS4} (and {IK4})},
  howpublished = {arXiv:2609.24922v2 [cs.LO]}, year = {2026},
  url = {https://arxiv.org/abs/2609.24922v2}
}

@phdthesis{simpson,
  author = {Simpson, Alex K.},
  title = {The Proof Theory and Semantics of Intuitionistic Modal Logic},
  school = {University of Edinburgh}, year = {1994},
  url = {https://era.ed.ac.uk/items/dfbe8e8f-8055-47ee-95f2-95ee80dd33cb}
}

@inproceedings{peng,
  author = {Peng, Yu and Lin, Zhe and Liang, Fei},
  title = {On the Finite Model Property of Weak Intuitionistic Tense Logic},
  editor = {Ghosh, Sujata and Icard, Thomas},
  booktitle = {Logic, Rationality, and Interaction ({LORI} 2021)},
  series = {LNCS}, volume = {13039}, pages = {174--182},
  publisher = {Springer}, address = {Cham}, year = {2021},
  doi = {10.1007/978-3-030-88708-7_14}
}

@article{ge,
  author = {Ge, Xue},
  title = {Symmetry Tense {Heyting} Algebras},
  journal = {Studies in Logic}, volume = {15}, number = {3},
  pages = {18--35}, year = {2022},
  url = {https://studiesinlogic.sysu.edu.cn/sites/default/files/2022-10/1674-3202(2022)-03-0018-18.pdf}
}

@inproceedings{ywl,
  author = {Yu, Zhe and Wang, Yiheng and Lin, Zhe},
  title = {Decidability of {Horn} Sequents over Intuitionistic Tense Logic {S4}},
  editor = {Liao, Beishui and Pang, Jun and Rienstra, Tjitze},
  booktitle = {Logics for New-Generation {AI}, Fourth International Workshop ({LNGAI} 2024)},
  pages = {92--103}, publisher = {College Publications}, address = {London},
  year = {2024}, url = {https://www.collegepublications.co.uk/downloads/LNGAI00004.pdf}
}

@misc{wzpl,
  author = {Wang, Yiheng and Zhan, Hao and Peng, Yu and Lin, Zhe},
  title = {Involutive Commutative Residuated Lattice without Unit: Logics and Decidability},
  howpublished = {arXiv:2303.05672v1 [math.LO]}, year = {2023},
  url = {https://arxiv.org/abs/2303.05672}
}
\end{document}